\documentclass[11pt,a4paper]{article}
\usepackage[T1]{fontenc}
\usepackage[utf8]{inputenc}
\usepackage{lmodern}
\usepackage{amsmath,amssymb,amsthm}
\usepackage[margin=2.4cm]{geometry}
\usepackage{indentfirst}
\usepackage{booktabs}
\usepackage[labelsep=period]{caption}

\newtheorem{theorem}{Theorem}
\newtheorem{lemma}{Lemma}
\newtheorem{proposition}{Proposition}
\numberwithin{equation}{section}
\allowdisplaybreaks
\renewcommand{\Re}{\operatorname{Re}}
\renewcommand{\Im}{\operatorname{Im}}
\newcommand{\E}{\mathbb E}
\newcommand{\Pb}{\mathbb P}
\newcommand{\R}{\mathbb R}
\newcommand{\eps}{\varepsilon}
\newcommand{\vt}{\vartheta}
\newcommand{\vk}{\varkappa}
\newcommand{\ts}{\vt_*}

\title{\vspace{-1.2cm}The rate of convergence of the Whitney constants}
\author{Dimiter Petkov Tsvetkov\\[2pt] {\small\texttt{dimiter.p.tsvetkov@gmail.com}}}
\date{}

\begin{document}
\maketitle

\begin{quotation}\small
\textbf{Abstract.} The Whitney constant $W_n$ is the smallest number for which Whitney's inequality~\cite{W} of order $n$ holds for all continuous functions on a compact interval. We prove that $W_n-\frac12=n^{-1+o(1)}$ (Theorem~\ref{T2}). This answers a question of Kryakin~\cite{KB} about the rate of convergence. The asymptotic estimate for the corresponding constants $W_n^*$ on the half-line, known as Beurling's constants, is improved as well (Theorem~\ref{T1}).


\end{quotation}

\section{Introduction}

Let $f$ be a continuous real function on an interval $\mathcal I$ and
\[
\omega_n(f)=\sup\Bigl|\sum_{j=0}^n(-1)^{n-j}\binom njf(x+jh)\Bigr|,
\]
where the supremum is over all $h>0$ and $x$ with $x,x+h,\dots,x+nh\in\mathcal I$. By $E_{n-1}(f)$ we denote the distance in the uniform norm from $f$ to the polynomials of degree at most $n-1$. Whitney~\cite{W} proved that $E_{n-1}(f)\le W\,\omega_n(f)$ with a constant $W$ that depends only on $n$. The smallest constant for a compact interval is denoted by $W_n$ and does not depend on the interval. The smallest constant for $[0,\infty)$ is denoted by $W_n^*$. Kryakin denotes it by $B_n$ in honour of Beurling~\cite{KB}, and it is also called Beurling's constant. Whitney proved that $\frac12\le W_n^*\le W_n$ and that $W_1=W_2=\frac12$~\cite{W} (see also Section~\ref{s2}).

Brudnyi obtained $W_n=O(n^{2n})$~\cite{Br}, Ivanov and Takev obtained $W_n=O(n\ln n)$~\cite{IT}, and Binev obtained $W_n=O(n)$~\cite{Bi}. Sendov conjectured that $W_n\le1$~\cite{S1} and later that $W_n\le W_3$ for $n\ge4$ and $W_n\to\frac12$~\cite{S2}. He proved that the constants are bounded~\cite{S2}, \cite{S3}. Kryakin obtained $W_n\le3$~\cite{K1}, and Gilewicz, Kryakin and Shevchuk obtained $W_n\le2+e^{-2}$~\cite{GKS} (see also the survey~\cite{K2}). The inequality $W_n\le1$ was known for $n\le8$ (see~\cite{BK}), and for $n=5,6,7$ it was proved by Zhelnov~\cite{Zh}. The general theory is presented in the monographs~\cite{DL}, \cite{DS}. In December 2026 Kryakin announced $W_n=\frac12+O(\ln^{-2}n)$ and stated explicitly that the exact rate of decrease of $W_n-\frac12$ and $W_n^*-\frac12$ had not been found~\cite{KB}. The preprint of Solyanik~\cite{So} presents proofs of these conjectures of Sendov and of the estimates
\begin{equation}\label{old}
\frac12+2^{-n-1}\le W_n^*\le W_n\le\frac12+O(n^{-1/3})\qquad(n\ge3).
\end{equation}
It is left open there whether the exponent $\frac13$ can be improved. There is an exponential gap between the two bounds in~\eqref{old}. Here we find the exact exponent.

Let
\[
\Phi(\zeta)=(2\pi)^{-1/2}\int_{-\infty}^\zeta e^{-s^2/2}ds
\]
be the standard normal distribution function, extended to the complex plane. There is a unique function $N\in L_1(\R)$ for which
\begin{equation}\label{Ndef}
\int_{\R}N(\vt)e^{i\tau\vt}d\vt=\frac1{\Phi(i\tau)}\qquad(\tau\in\R).
\end{equation}
It is real and analytic, it is positive on some ray $(-\infty,\ts)$ and it changes sign at $\ts$ (Lemma~\ref{L2}). Numerically, $\ts=1.298761\ldots$ (Section~\ref{s10}).

\begin{theorem}\label{T2}
As $n\to\infty$, we have $W_n-\frac12=n^{-1+o(1)}$. More precisely,
\begin{equation}\label{two}
\frac1n\exp\bigl(-(\ts+o(1))\sqrt{\ln n}\,\bigr)\le W_n-\frac12\le C\,\frac{\ln^5n}n,
\end{equation}
where $C$ is an absolute constant and the right-hand inequality holds for every $n\ge2$.
\end{theorem}

\begin{theorem}\label{T1}
As $n\to\infty$, we have $\displaystyle W_n^*=\frac12+\frac1n\exp\bigl(-(\ts+o(1))\sqrt{\ln n}\,\bigr)$.
\end{theorem}

The left-hand inequality in~\eqref{two} follows from Theorem~\ref{T1}, because $W_n\ge W_n^*$. To the best of our knowledge, both inequalities are new. From~\eqref{old} it follows only that $W_n-\frac12$ lies between $2^{-n-1}$ and $O(n^{-1/3})$. The exponent $\frac13$ is replaced by $1$, which cannot be improved, and the lower bound becomes polynomially small instead of exponentially small.

\medskip\textbf{The main idea of the proofs.} Let $E,E_1,E_2,\dots$ be independent exponential random variables with mean $1$ and let $Z=\max(E_1,\dots,E_n)$. Since
\[
1-(1-e^{-t})^n=\Pb(Z>t),
\]
averaging the $n$th differences over the step $h$ is described by the law of $Z$. If $E$ had the law of $YZ$ with some random variable $Y\ge0$ independent of $Z$, then for bounded $f$ and $x<y$ the difference $f(x)-f(y)$ would be an average of $n$th differences starting at $x$. Then we would have $|f(x)-f(y)|\le\omega_n(f)$ and $W_n^*=\frac12$. Such a representation exists exactly when $n\le2$ (Proposition~\ref{P1}). For $n\ge3$ we replace the law of $Y$ by a kernel that changes sign. Its negative part controls $W_n^*-\frac12$ both from above and from below. We find the kernel by means of the Mellin transform, and the function $\Phi$ comes from the central limit theorem for the gamma distribution with parameter about $\ln n$.

\medskip\textbf{Relation to~\cite{KB} and~\cite{So}.} The proof of the upper bounds follows the scheme of~\cite{So}. The averaging over the step by means of the variable $Z$ is used both in the notes linked in~\cite{KB} and in~\cite{So}. The polynomials of Lemma~\ref{L6} are Kryakin's interpolation in the mean~\cite{K1} on the grid $0,s,\dots,ns$ with a variable step~$s$. An estimate of the type of Lemma~\ref{L6}(a) was found by Shchehlov (see~\cite{KB}). Lemma~\ref{L6}, the treatment of the steps for which some of the nodes fall outside the interval, and the criterion of Lemma~\ref{L8} are adapted from~\cite{So}. There the averaging is inverted approximately by a finite series, which leads to the exponent $\frac13$. The inversion used here together with the sign of its kernel (Lemmas~\ref{L2}--\ref{L5}), the connection with scale mixtures, Lemma~\ref{L1}, and the estimates in Theorems~\ref{T2} and~\ref{T1} that follow from them are new. The narrow peak at zero in the proof of Lemma~\ref{L1} appears in these sources as well. All proofs are given in full, and the results do not depend on~\cite{KB} and~\cite{So}.

\section{Differences and exponential variables}\label{s2}

Let
\[
b_j=(-1)^j\binom nj\quad\text{and}\quad D_hf(x)=\sum_{j=0}^nb_jf(x+jh).
\]
This is the $n$th difference up to sign. Throughout, $H=1+\frac12+\dots+\frac1n$, so $\ln n<H\le1+\ln n$. The letters $c$ and $C$ denote positive absolute constants, not necessarily the same at each occurrence. The number $n$ is assumed to be sufficiently large whenever this is needed.

The density of $Z$ is
\[
ne^{-t}(1-e^{-t})^{n-1}=\sum_{j=1}^n(-1)^{j-1}\binom njje^{-jt}.
\]
Hence
\begin{equation}\label{B}
B(w):=\sum_{j=1}^n(-1)^{j-1}\binom njj^{-w}=\frac{\E Z^w}{\Gamma(1+w)}
\end{equation}
for $\Re w>-1$, and by analytic continuation $\E Z^w=\Gamma(1+w)B(w)$ also for $\Re w>-n$, where at the points $w=-1,\dots,-n+1$ the right-hand side is understood as a limit. We put $\varphi(w)=\E(Z/H)^w$. Then
\[
1/B(w)=\Gamma(1+w)H^{-w}/\varphi(w).
\]

\begin{lemma}\label{L1}
Let $q\not\equiv0$ be a bounded measurable function on $(0,\infty)$ with $q(t)\to0$ as $t\to0$ and $\E\,q(h/Z)\ge0$ for every $h>0$. Let $u(x)=\E\,q(x/E)$. Then for every $x>0$
\[
W_n^*\ge\frac12-\frac{u(x)}{4\sup|q|}.
\]
\end{lemma}

\begin{proof}
Let $\|q\|=\sup|q|$, $\tilde q(\tau)=q(1/\tau)$ and $u(0)=0$. We have
\[
u(x)=\int_0^\infty\tilde q(\tau)xe^{-x\tau}d\tau=-\int_0^\infty\tilde q(\tau)\,\partial_\tau e^{-x\tau}d\tau.
\]
For $x>0$ this gives
\[
D_hu(x)=-\int_0^\infty\tilde q(\tau)\,\partial_\tau\bigl[e^{-x\tau}(1-e^{-h\tau})^n\bigr]d\tau .
\]
The function in the brackets has a concave logarithm, so it increases from $0$ to a maximum of at most $1$ and then decreases to $0$. Hence $|D_hu(x)|\le2\|q\|$. For $x=0$ the term with $j=0$ is zero and
\[
D_hu(0)=-\int_0^\infty\tilde q(\tau)\,\partial_\tau(1-e^{-h\tau})^n\,d\tau=-\E\,\tilde q(Z/h)=-\E\,q(h/Z)\in[-\|q\|,0].
\]
The function $u$ is uniformly continuous on $[0,\infty)$, because $u(x)\to0$ as $x\to0$ and, as a function of $\ln x$, it is a convolution of a bounded function with an integrable one.

Let $\eta=1/(2\|q\|)$ and $f_\mu(x)=e^{-\mu x}+\eta u(x)$, $\mu>0$. Then
\[
D_hf_\mu(x)=e^{-\mu x}(1-e^{-\mu h})^n+\eta D_hu(x).
\]
The first term lies in $[0,1]$ and the second in $[-1,1]$, so $D_hf_\mu\ge-1$. For $x\ge\mu^{-1/2}$ the first term is at most $e^{-\sqrt\mu}$. For $x\le\mu^{-1/2}$ we have
\[
D_hu(x)\le D_hu(0)+2^n\sup_{|x'-x''|\le\mu^{-1/2}}|u(x')-u(x'')|\le o(1),
\]
as $\mu\to\infty$. Consequently $\omega_n(f_\mu)\le1+o(1)$. The only polynomials at a finite distance from a bounded function on $[0,\infty)$ are the constants. Hence
\[
E_{n-1}(f_\mu)=\tfrac12(\sup f_\mu-\inf f_\mu)\ge\tfrac12\bigl(f_\mu(0)-f_\mu(x)\bigr)\longrightarrow\tfrac12-\tfrac\eta2u(x)\qquad(\mu\to\infty).\qedhere
\]
\end{proof}

The same computation for $e^{-\mu x}$ alone gives $W_n^*\ge\frac12$. The inequality $W_n^*\le W_n$ is seen as follows. If $\omega_n(f)\le1$ on $[0,\infty)$, then for every $r\ge1$ there is a polynomial $p_r$ of degree at most $n-1$ with $|f-p_r|\le W_n$ on $[0,r]$. These polynomials are uniformly bounded on $[0,1]$, and each of their limit points $p$ as $r\to\infty$ satisfies $|f-p|\le W_n$ on the whole half-line.

\begin{proposition}\label{P1}
A random variable $Y\ge0$ independent of $Z$ for which $YZ$ has the law of $E$ exists exactly when $n\le2$.
\end{proposition}

\begin{proof}
For $n=1$ we take $Y=1$. For $n=2$ we have
\[
1/B(w)=(2-2^{-w})^{-1}=\sum_{k\ge0}2^{-k-1}2^{-kw}
\]
and the variable with $\Pb(Y=2^{-k})=2^{-k-1}$ works, because
\[
\E Y^{i\lambda}\,\E Z^{i\lambda}=\Gamma(1+i\lambda)=\E E^{i\lambda}.
\]

Let $n\ge3$ and suppose that $YZ$ has the law of $E$. For real $w\ge0$ we have
\[
\E Y^w=\Gamma(1+w)/\E Z^w=1/B(w).
\]
Since $B(w)\to n$ as $w\to\infty$, we obtain $\Pb(Y>1)=0$ and $\Pb(Y=1)=\frac1n$. Further,
\[
\frac1{B(w)}=\frac1n+a\,2^{-w}-b\,3^{-w}+O(4^{-w}),\qquad a=\binom n2n^{-2},\quad b=\binom n3n^{-2}>0 .
\]
Hence $\E[(2Y)^w;Y<1]\to a$, which gives $\Pb(\frac12<Y<1)=0$ and $\Pb(Y=\frac12)=a$. We are left with
\[
\E[Y^w;Y<\tfrac12]=-b\,3^{-w}+O(4^{-w}),
\]
which is negative for large $w$, a contradiction.
\end{proof}

\section{The function $N$}

Let
\[
T(\zeta)=\int_0^\infty e^{\zeta v-v^2/2}dv=\sqrt{2\pi}\,e^{\zeta^2/2}\,\Phi(\zeta),\qquad \zeta\in\mathbb C.
\]

\begin{lemma}\label{L2}
\textup{(a)}
\[
T(\zeta)=-\zeta^{-1}\bigl(1+O(|\zeta|^{-1})\bigr)
\]
for $\Re\zeta\le1$, $|\zeta|\ge1$. There is $a_0\in(0,1)$ such that $|T(\zeta)|\ge c/(1+|\zeta|)$ for $\Re\zeta\le a_0$.

\textup{(b)} The function
\begin{equation}\label{N}
N(\vt)=\frac1{2\pi i}\int_{\Re\zeta=a}\frac{e^{-\vt\zeta}}{\Phi(\zeta)}\,d\zeta
\end{equation}
does not depend on $a\le a_0$, it is real and analytic on $\R$, $|N(\vt)|\le C_ae^{-a\vt}$ for every $a\le a_0$, and~\eqref{Ndef} holds.

\textup{(c)}
\[
\int_{-\infty}^xN(s)e^{xs-s^2/2}ds=1
\]
for every $x\in\R$.

\textup{(d)} The function $N$ has a smallest zero $\ts$. This zero is positive and simple, $N>0$ on $(-\infty,\ts)$ and $N<0$ on some interval $(\ts,\ts+\delta_0)$.

\textup{(e)} For $a\le0$ we have
\[
A(a):=(2\pi)^{-1/2}\int_{\R}e^{-\tau^2/2}T(a+i\tau)^{-1}d\tau=e^{a^2/2}N(a)
\]
and
\[
c(1+|a|)\le A(a)\le C(1+|a|).
\]

\end{lemma}

\begin{proof}
(a) Two integrations by parts give
\[
T(\zeta)=-\zeta^{-1}-\zeta^{-2}\int_0^\infty(1-v^2)e^{\zeta v-v^2/2}dv,
\]
and the last integral is bounded for $\Re\zeta\le1$. Let $\zeta=a+i\tau$, $a\le0$. If $\tau\ne0$, then
\[
\Im T(\zeta)=\int_0^\infty e^{av-v^2/2}\sin(\tau v)\,dv\ne0,
\]
because the first factor is strictly decreasing. Moreover, $T(a)>0$. Hence $T\ne0$ for $\Re\zeta\le0$. The second statement follows from continuity and from the asymptotics.

(b) From (a) we have
\begin{equation}\label{Phi}
|\Phi(\zeta)|^{-1}\le C(1+|\zeta|)\exp\bigl(\tfrac12(\Re\zeta)^2-\tfrac12(\Im\zeta)^2\bigr)\qquad(\Re\zeta\le a_0),
\end{equation}
which allows us to move the contour and gives the estimate for $N$. This estimate shows that $N\in L_1(\R)$, and~\eqref{Ndef} follows from~\eqref{N} with $a=0$ by Fourier inversion. Since $\Phi(\bar\zeta)=\overline{\Phi(\zeta)}$, the function $N$ is real. By~\eqref{Phi} the integral in~\eqref{N} converges for all complex $\vt$, so $N$ extends to an entire function.

(c) The Fourier transforms of $N$, of $e^{-v^2/2}\mathbf 1_{v>0}$ and of $e^{-x^2/2}$ are, respectively,
\[
1/\Phi(i\tau),\qquad T(i\tau)\quad\text{and}\quad \sqrt{2\pi}e^{-\tau^2/2}=T(i\tau)/\Phi(i\tau).
\]
Hence
\[
\int_{-\infty}^xN(s)e^{-(x-s)^2/2}ds=e^{-x^2/2}.
\]

(e) The equality follows from
\[
e^{-\tau^2/2}/T(\zeta)=e^{-a^2/2-ia\tau}/(\sqrt{2\pi}\,\Phi(\zeta))
\]
for $\zeta=a+i\tau$ and from~\eqref{N}. By (a), $A(a)=|a|+O(1)$ as $a\to-\infty$. The upper and lower bounds follow from continuity once we prove that $N>0$ on $(-\infty,0]$. This is done in (d) below, where only (c) and this asymptotic formula are used.

(d) Let $m(s)=N(s)e^{-s^2/2}$. Differentiating (c), we obtain
\begin{equation}\label{M}
m(x)e^{x^2}=-M(x),\qquad M(x)=\int_{-\infty}^xs\,m(s)e^{xs}ds .
\end{equation}
By the asymptotics in (e), $N>0$ near $-\infty$. If the smallest zero $x_1$ exists and $x_1\le0$, then $M(x_1)<0$ and~\eqref{M} gives $m(x_1)>0$, a contradiction. Consequently $N>0$ on $(-\infty,0]$. Suppose that $N>0$ everywhere. Then $M(x)<0$ for $x>0$, and hence
\[
e^x\int_1^2m(s)\,ds\le\int_0^xs\,m(s)e^{xs}ds<\int_{-\infty}^0|s|m(s)\,ds\qquad(x\ge2),
\]
which is impossible as $x\to\infty$. Hence there is a smallest zero $\ts>0$. At this zero
\[
M(\ts)=0\quad\text{and}\quad M'(\ts)=\int_{-\infty}^{\ts}s^2m(s)e^{\ts s}ds>0,
\]
so that $m(x)e^{x^2}$ has a negative derivative at $\ts$. Hence $N'(\ts)<0$ and the zero is simple.
\end{proof}

\section{The moments of $Z$}

Let $c_n=ne^{-H}\in[e^{-1},1]$,
\[
\vk(\omega)=\prod_{j=1}^n(1-\tfrac\omega j)e^{\omega/j}\quad\text{and}\quad X=Z-H.
\]
From
\[
\E e^{\omega Z}=n\int_0^\infty e^{(\omega-1)t}(1-e^{-t})^{n-1}dt=\prod_{j=1}^n(1-\tfrac\omega j)^{-1}
\]
it follows that $\E e^{\omega X}=1/\vk(\omega)$ for $\Re\omega<1$.

\begin{lemma}\label{L3}
Let $w=\omega H$, $\zeta=(w-H)/\sqrt H$ and
\begin{equation}\label{reg}
-\tfrac2H\le\Re\omega\le1+\tfrac1H,\qquad|\Im\omega|\le\ln^2H .
\end{equation}
For sufficiently large $n$ the following statements hold.

\textup{(a)}
\[
\varphi(w)\ne0\quad\text{and}\quad |\varphi(w)|^{-1}\le C\bigl(|1-\omega|+H^{-1/2}\bigr)(1+|\omega|)\,e^{\pi|\Im\omega|/2}.
\]

\textup{(b)}
\[
\varphi(w)^{-1}=\vk(\omega)+O_\delta(H^{-1/2}),
\]
if $|\Im\omega|\le1$ and $|1-\omega|\ge\delta>0$.

\textup{(c)}
\[
\varphi(w)^{-1}=\dfrac{1+\eta}{c_n\sqrt H\,T(\zeta)},
\]
where for every $\eps\le c$ we have $|\eta|\le C\eps+o(1)$ uniformly for $|1-\omega|\le\eps$.

\textup{(d)}
\[
B(H+\sqrt H\zeta)=n\,\Phi(\zeta)(1+o(1))
\]
uniformly for $\zeta$ in every compact subset of $\{\Re\zeta\le0\}$.

\textup{(e)}
\[
|\varphi(w)^{-1}-1|\le C(1+|w|)/H
\]
for $-2\le\Re w\le1$, $|\Im w|\le H$.
\end{lemma}

\begin{proof}
The density of $X$ is
\[
f(u)=c_ne^{-u}(1-c_ne^{-u}/n)^{n-1},\qquad u>-H,
\]
and $(Z/H)^w=e^{\omega L(X)}$ with $L(u)=H\ln(1+\frac uH)$. The function $f$ is entire and $L$ is analytic for $\Re u>-H$. Below we consider them for complex $u$ as well. We shall use that $L(x)\le x$,
\begin{equation}\label{Lu}
x-L(x)\ge\frac{x^2}{2(H+x)}\ \ (x\ge0),\qquad|L(u)-u|\le\frac{C(1+|u|^2)}H\ \ (\Re u\ge-\tfrac H2,\ |\Im u|\le2).
\end{equation}
The contribution of the event $Z<H/2$ to $\varphi(w)$ and to $\E e^{\omega X}$ is $O(\exp(-n^{1/3}))$, because for $t\le\frac H2$ the density of $Z$ is at most $n\min(t,1)^3e^{-c\sqrt n}$. We write
\[
f(u)=c_ne^{-u}\mathbf 1_{\Re u\ge0}+f_1(u).
\]
From $|(1-\frac zn)^{n-1}-1|\le2|z|$ for $|z|\le1$ it follows that $|f_1(u)|\le2e^{-2\Re u}$ for $\Re u\ge0$.

\smallskip\emph{Case 1.} Let $|\Im\omega|\le1$ and
\[
S(w)=\int_0^\infty e^{-u+\omega L(u)}du .
\]
On $[-\frac H2,0]$ we have
\[
0\le f(u)\le e^{|u|}\exp(-ce^{|u|}),
\]
and the functions $e^{\omega L(u)}$ and $e^{\omega u}$ are bounded there and are $O(e^{3u/2})$ for $u\ge0$. With the help of~\eqref{Lu} we obtain
\begin{equation}\label{SR}
\varphi(w)=c_nS(w)+R(\omega)+O(H^{-1}),\qquad\frac1{\vk(\omega)}=\frac{c_n}{1-\omega}+R(\omega)+O(H^{-1}),
\end{equation}
where
\[
R(\omega)=\int_{-H/2}^\infty f_1(u)e^{\omega u}du=O(1).
\]
For $\Re\omega<1$ the remainder in the second equality is the integral of $f(u)e^{\omega u}$ over $[-H,-\frac H2]$. It is an entire function of $\omega$, and it is $O(\exp(-n^{1/3}))$ in the whole region~\eqref{reg}. Hence, by analytic continuation, the second equality holds in the whole region~\eqref{reg} except at the point $\omega=1$.

Let $g_0(u)=u-\omega L(u)$. Then $g_0'(u)=\frac{u+H(1-\omega)}{H+u}$, $g_0''(u)=\frac{\omega H}{(H+u)^2}$ and by~\eqref{Lu}
\[
|e^{-g_0(u)}|\le(1+\tfrac uH)\exp(-\tfrac{u^2}{2(H+u)}),
\]
so $\int_0^\infty|e^{-g_0}|du\le C\sqrt H$. If $|1-\omega|\ge4/\sqrt H$, then
\[
|u+H(1-\omega)|\ge\frac12H|1-\omega|
\]
for $u\ge0$, and integration by parts gives
\begin{equation}\label{S1}
S(w)=\frac1{g_0'(0)}-\int_0^\infty e^{-g_0}\frac{g_0''}{g_0'^2}du=\frac1{1-\omega}+O\bigl(H^{-1/2}|1-\omega|^{-2}\bigr).
\end{equation}
If $|\zeta|\le K$, we put $u=\sqrt Hv$. Then
\[
-g_0(u)=\zeta v-\tfrac12v^2+O_K\bigl((v^2+v^3)H^{-1/2}\bigr)\qquad(0\le v\le H^{1/8}),
\]
and the part of the integral with $v\ge H^{1/8}$ is $O(\exp(-cH^{1/4}))$ by the estimate for $|e^{-g_0}|$. Hence
\[
S(w)=\sqrt H\,(T(\zeta)+O_K(H^{-1/2})).
\]
For $|\zeta|\ge K$, from $1-\omega=-\zeta/\sqrt H$, \eqref{S1} and Lemma~\ref{L2}(a) we obtain
\[
S(w)=\sqrt H\,T(\zeta)\bigl(1+O(\tfrac1K)\bigr).
\]
Consequently
\begin{equation}\label{S2}
S(w)=\sqrt H\,T(\zeta)(1+o(1))\qquad\text{uniformly for }|\Im\omega|\le1 .
\end{equation}
Moreover,
\[
|\sqrt HT(\zeta)|\ge c\,(|1-\omega|+H^{-1/2})^{-1}
\]
by Lemma~\ref{L2}(a) (in~\eqref{reg} we have $\Re\zeta\le H^{-1/2}<a_0$). From this and from~\eqref{SR} we obtain (c), and for $|1-\omega|\ge\delta$ we obtain from~\eqref{SR} and~\eqref{S1} the equality
\[
\varphi(w)=1/\vk(\omega)+O_\delta(H^{-1/2}).
\]
The function $\vk$ is bounded for $|\omega|\le3$ uniformly in $n$, so (b) is true. From (b) and (c) with a suitably small $\delta=\eps$ we obtain (a) for $|\Im\omega|\le1$.

(d) We have
\[
\varphi(w)=c_n\sqrt H(T(\zeta)+o(1)).
\]
By Stirling's formula
\[
\frac{H^w}{\Gamma(1+w)}=\frac{e^{H-\zeta^2/2}}{\sqrt{2\pi H}}(1+o(1)),\quad\text{so}\quad B(w)=\frac{c_ne^H}{\sqrt{2\pi}}e^{-\zeta^2/2}T(\zeta)(1+o(1))=n\,\Phi(\zeta)(1+o(1)).
\]

(e) For $X\ge-\frac H2$ and $-2\le\Re w\le1$ we have
\[
|(Z/H)^w-1|\le C|w|\frac{|X|}H(1+|X|),
\]
and $\E|X|(1+|X|)\le C$. The event $X<-\frac H2$ contributes $O(\exp(-n^{1/3}))$, as at the beginning of the proof. It remains to apply (a).

\smallskip\emph{Case 2.} It remains to prove (a) for $1\le\sigma\le\ln^2H$, where $\sigma=|\Im\omega|$. We may assume that $\Im\omega=\sigma$. Let $\eta_0=\frac\pi2-\frac1{2\sigma}\ge1$. We move the contour of integration from $u=x$ to $u=x+i\eta_0$, $x\ge-\frac H2$. For $0\le y\le\eta_0$ and $\alpha=c_ne^{-x}/n$ we have $\alpha\le\sqrt{e/n}<\cos y$, because $\cos y\ge\sin\frac1{2\sigma}\ge\frac1{4\sigma}$. Hence
\[
|1-\alpha e^{-iy}|^2\le1-\alpha\cos y
\]
and
\begin{equation}\label{fc}
|f(x+iy)|\le e^{-x}\exp\bigl(-c\,e^{-x}\cos y\bigr).
\end{equation}
From
\[
L(x+iy)=L(x)+iy\frac H{H+x}+O(\tfrac1H)
\]
it follows that
\begin{equation}\label{eL}
|e^{\omega L(x+iy)}|\le C\exp\Bigl(\Re\omega\,L(x)-\sigma y+\sigma y\,\frac x{H+x}\Bigr).
\end{equation}
On the vertical segment $x=-\frac H2$ the integrands are $O(\exp(-n^{1/3}))$. We move the contour for the functions $fe^{\omega L}$ and $fe^{\omega u}$, which are analytic in the strip, and only then separate $f_1$. We put $e_\sigma=e^{-\sigma\eta_0}=e^{1/2-\pi\sigma/2}$. As in Case 1,
\[
\varphi(w)=c_nS_\sigma+R_\sigma+O(\exp(-n^{1/3})),\qquad S_\sigma=\int_0^\infty e^{-g_0(x+i\eta_0)}dx,\quad R_\sigma=\int_{-H/2}^\infty(f_1e^{\omega L})(x+i\eta_0)\,dx,
\]
and $1/\vk(\omega)$ is equal to the same expression with $u$ in place of $L(u)$, that is,
\[
c_n\frac{e^{(\omega-1)i\eta_0}}{1-\omega}+\int_{-H/2}^\infty(f_1e^{\omega u})(x+i\eta_0)\,dx+O(\exp(-n^{1/3})).
\]
For $\Re\omega<1$ this is a shift of the contour. The remainder is again an entire function of $\omega$, and its estimate does not use the condition $\Re\omega<1$. For fixed $\eta_0$ the other terms are analytic in $\omega$ for $\Re\omega<2$, $\omega\ne1$, so the equality remains true for $1\le\Re\omega\le1+\frac1H$ as well.

By~\eqref{Lu}, \eqref{fc} and~\eqref{eL} the modulus of the difference of the two integrals with $f_1$ is at most
\[
Ce_\sigma\frac\sigma H\Bigl(\int_0^\infty(1+x^2)e^{-x/4}dx+\int_0^\infty(1+x^2)e^{x}\exp\bigl(-c\,\tfrac{e^x}\sigma\bigr)dx\Bigr)\le Ce_\sigma\frac{\sigma^3}H .
\]
For $S_\sigma$ we integrate by parts again. For $u=x+i\eta_0$ we have $|u+H(1-\omega)|\ge\frac12H\sigma$, which gives $|g_0''/g_0'^2|\le\frac C{H\sigma}$. Moreover,
\[
|e^{-g_0(u)}|\le Ce_\sigma(1+\tfrac xH)\exp\bigl(-\tfrac{x^2}{2(H+x)}+\tfrac{2\sigma x}{H+x}\bigr)
\]
and the integral of this function is $O(e_\sigma\sqrt H)$. Since $L(i\eta_0)=i\eta_0+O(\frac1H)$, the boundary term equals $e^{(\omega-1)i\eta_0}/(1-\omega)$ up to $O(e_\sigma/H)$. Consequently
\[
S_\sigma=\frac{e^{(\omega-1)i\eta_0}}{1-\omega}+O(e_\sigma H^{-1/2}).
\]
Adding up, we obtain
\[
\varphi(w)=\frac1{\vk(\omega)}+O\bigl(e_\sigma\sigma^3H^{-1/2}\bigr).
\]
But
\[
\vk(\omega)=\frac{e^{\gamma\omega}}{\Gamma(1-\omega)}\bigl(1+O(\tfrac{\sigma^2}n)\bigr),
\]
where $\gamma$ is Euler's constant, and by Stirling's formula $|\vk(\omega)|\le C\sigma e^{\pi\sigma/2}$. Hence
\[
\vk(\omega)\varphi(w)=1+O(\sigma^4H^{-1/2})=1+o(1)
\]
and (a) is proved here as well.
\end{proof}

\section{The kernel}

We shall use that for $x\ge0$, $\lambda\in\R$
\begin{equation}\label{G}
|\Gamma(1+x+i\lambda)|\le\Gamma(1+x)\exp\Bigl(-c\min\bigl(\tfrac{\lambda^2}{1+x},|\lambda|\bigr)\Bigr),\qquad|\Gamma(1+x+i\lambda)|\le\Gamma(1+x)\,2^{-|\lambda|/4}\ \ (|\lambda|\ge2x+2),
\end{equation}
which follows from
\[
|\Gamma(1+x+i\lambda)/\Gamma(1+x)|^2=\prod_{k\ge1}\bigl(1+\tfrac{\lambda^2}{(x+k)^2}\bigr)^{-1}.
\]
For $-2\le x\le0$, $|\lambda|\ge1$ we have $|\Gamma(1+x+i\lambda)|\le Ce^{-|\lambda|}$.

Let $960H\le L\le\frac13H\ln^2H$ and let $\chi$ be a smooth even function such that $0\le\chi\le1$, $\chi(\lambda)=1$ for $|\lambda|\le L$, $\chi(\lambda)=0$ for $|\lambda|\ge2L$ and $|\chi^{(m)}|\le CL^{-m}$ for $m\le3$. Let $P$ be holomorphic in a neighbourhood of the strip $-2\le\Re w\le H+1$ and suppose that $P(\bar w)=\overline{P(w)}$ and that in this strip
\begin{gather}
|P(w)-1|\le n^{-20}\ \ (|\Im w|\le240H),\qquad|P(w)|\le n\ \ (|\Im w|\le2L+1),\label{P1c}\\
\Bigl|P(w)\frac{\Gamma(1+w)}{\varphi(w)}\Bigr|\le n^{-60}\,\Gamma\bigl(1+\max(\Re w,0)\bigr)\ \ (L-1\le|\Im w|\le2L+1).\label{P2c}
\end{gather}
We put
\begin{equation}\label{k}
k(z)=\frac1{2\pi i}\int_{\Re w=0}\chi(\Im w)\,P(w)\,\frac{\Gamma(1+w)}{\varphi(w)}\,z^{-w-1}dw\qquad(z>0).
\end{equation}

\begin{lemma}\label{L4}
For sufficiently large $n$ we have $k=k_1+r$ with real $k_1$ and $r$, where
\[
|r(z)|\le n^{-50}z^{-1}(1+\ln^2z)^{-1}.
\]
Moreover, the following statements hold.

\textup{(a)} $k_1(z)=e^{-z}+O(1/H)$ for $0<z<1$.

\textup{(b)} $0<k_1(z)\le Ce^{-z}$ for $1\le z\le H$.

\textup{(c)}
\[
|k_1(z)|\le C\,\Gamma(1+H)z^{-H-1}
\]
for $z\ge H$.

\textup{(d)} For every $K$, uniformly for $0\le\vt\le K$ and $z=He^{\vt/\sqrt H}$, we have
\[
z\,k_1(z)=\frac{\sqrt H}n\,e^{-\vt\sqrt H}\bigl(N(\vt)+o(1)\bigr).
\]

The constants, the term $o(1)$ in \textup{(d)} and the bound from which $n$ is sufficiently large do not depend on the choice of $L$, $\chi$ and $P$.
\end{lemma}

\begin{proof}
Let
\[
F(w)=P(w)\Gamma(1+w)/\varphi(w).
\]
By Lemma~\ref{L3}(a), in the part $\Re w>-2$ of the region~\eqref{reg} with $\omega=w/H$ the function $F$ is holomorphic except for a pole at $w=-1$. We move the contour to $\Re w=c(z)$, where $c(z)=-\frac32$ for $z<1$ and $c(z)=\min(z,H)$ for $z\ge1$. The factor $\chi(\Im w)$ is not holomorphic, and by Stokes' formula it adds the term
\[
r(z)=\pm\frac1{2\pi i}\iint\chi'(\Im w)F(w)z^{-w-1}\,d\Re w\,d\Im w
\]
taken over the part of the strip between the two lines where $L\le|\Im w|\le2L$. There, by~\eqref{P2c},
\[
|F(w)|z^{-\Re w}\le Cn^{-60}\sqrt H,
\]
because
\[
\Gamma(1+x)z^{-x}\le\Gamma(1+x)x^{-x}\le C\sqrt{1+x}
\]
for $0\le x\le z$, and for $z<1$ we have $\Re w\le0$. For $|\ln z|\le1$ this already gives the estimate for $r$. For $|\ln z|\ge1$ it follows after two integrations by parts in $\Im w$, where the derivatives of $F$ are estimated by Cauchy's formula on discs of radius $\frac12$. We denote the remaining part of $k$ by $k_1$.

(a) We have
\[
k_1(z)=\frac{P(-1)}{\varphi(-1)}+\frac1{2\pi i}\int_{\Re w=-3/2}\chi F z^{-w-1}dw,
\]
and the same formula with $1$ in place of $\chi P/\varphi$ gives $e^{-z}$. On the contour we have $|z^{-w-1}|\le1$. For $|\Im w|\le H$ the difference $\chi P/\varphi-1$ is $O((1+|w|)/H)$ by Lemma~\ref{L3}(e) and~\eqref{P1c}, and the contribution of $|\Im w|\ge H$ is $O(1/n)$ by~\eqref{P1c}, Lemma~\ref{L3}(a) and the estimate for $\Gamma$ after~\eqref{G}.

(b) Let
\[
\gamma_z(\lambda)=\frac1{2\pi}e^z\Gamma(1+z+i\lambda)z^{-z-i\lambda-1}.
\]
The Mellin inversion formula for $\Gamma$ gives $\int_{\R}\gamma_zd\lambda=1$, and~\eqref{G} gives
\[
|\gamma_z(\lambda)|\le Cz^{-1/2}\exp(-c\min(\tfrac{\lambda^2}z,|\lambda|)).
\]
We have
\[
e^zk_1(z)=\int_{\R}\chi(\lambda)P(z+i\lambda)\gamma_z(\lambda)\varphi(z+i\lambda)^{-1}d\lambda .
\]
By~\eqref{P1c}, \eqref{G} and Lemma~\ref{L3}(a) the contribution of $|\lambda|\ge H$ is $O(n^{-c})$, and in the remaining part $P=1+O(n^{-20})$.

Let $\eps\in(0,\frac12)$ be fixed and let $1\le z\le(1-\eps)H$. For $|\lambda|\le H$, by Lemma~\ref{L3}(b),
\[
\varphi(z+i\lambda)^{-1}=\vk(\tfrac zH)+O_\eps(\tfrac{|\lambda|}H+H^{-1/2}).
\]
Consequently
\[
e^zk_1(z)=\vk(\tfrac zH)+O_\eps(H^{-1/2}).
\]
Since $C\ge\vk(x)\ge c_\eps>0$ for $0\le x\le1-\eps$, this proves (b) for such $z$.

Let $(1-\eps)H\le z\le H$, $a=(z-H)/\sqrt H\le0$ and $\lambda=\sqrt H\tau$. Then $\zeta=a+i\tau$ for $w=z+i\lambda$. For $|\tau|\le K$ we have
\[
\sqrt H\gamma_z(\sqrt H\tau)=(2\pi)^{-1/2}e^{-\tau^2/2}(1+O_K(\eps+H^{-1/2}))
\]
and by Lemma~\ref{L3}(c)
\[
c_n\sqrt H\varphi(w)^{-1}=T(a+i\tau)^{-1}(1+O(\eps)+o_K(1)).
\]
For $|\tau|\ge K$, by Lemma~\ref{L3}(a),
\[
\sqrt H|\varphi(w)|^{-1}\le C(1+|a|+|\tau|)(1+|\omega|)e^{\pi|\Im\omega|/2}
\]
and by~\eqref{G} the contribution is $O((1+|a|)e^{-cK})$. Hence
\[
c_n\sqrt H\,e^zk_1(z)=A(a)+(1+|a|)\bigl(O(e^{-cK})+O_K(\eps)+o_K(1)\bigr).
\]
By Lemma~\ref{L2}(e), $A(a)\ge c(1+|a|)$. We choose $K$ large, then $\eps$ small and finally $n$ large, and we obtain $k_1(z)>0$. The upper bound follows from
\[
A(a)\le C(1+|a|)\le C\sqrt H.
\]

(c) For $z\ge H$ the contour is $\Re w=H$. By Lemma~\ref{L3}(a) and~\eqref{G}
\[
|k_1(z)|\le C\,\Gamma(1+H)z^{-H-1}\int_{\R}\Bigl(\frac{|\lambda|}H+H^{-1/2}\Bigr)\exp\Bigl(-c\min\bigl(\tfrac{\lambda^2}H,|\lambda|\bigr)\Bigr)d\lambda\le C\,\Gamma(1+H)z^{-H-1}.
\]

(d) Since
\[
\Gamma(1+w)/\varphi(w)=H^w/B(w),
\]
for $z=He^{\vt/\sqrt H}$ and $\lambda=\sqrt H\tau$ we have
\[
z\,k_1(z)=\frac{\sqrt H}{2\pi n}\,e^{-\vt\sqrt H}\int_{\R}\chi P\;\frac n{B(H+i\sqrt H\tau)}\,e^{-i\vt\tau}d\tau .
\]
By Lemma~\ref{L3}(d)
\[
n/B(H+i\sqrt H\tau)\to1/\Phi(i\tau),
\]
and from Lemma~\ref{L3}(a), \eqref{G} and
\[
\Gamma(1+H)H^{-H}\le C\sqrt H/n
\]
we obtain the majorant
\[
C(1+|\tau|)\exp(-c\min(\tau^2,\sqrt H|\tau|)).
\]
By dominated convergence it remains to apply~\eqref{N} with $a=0$.
\end{proof}

\section{The lower bound in Theorem \ref{T1}}\label{s6}

Let $\ell=\lceil\log_2(20H)\rceil$ and
\[
g(y)=\prod_{i=0}^\ell\Bigl(\frac{\sin(4y/2^i)}{4y/2^i}\Bigr)^{2^{i+2}}\qquad(y\in\R).
\]
We have $0\le g\le1$ and $g(0)=1$. Since $\frac{\sin(\alpha y)}{\alpha y}$ is the characteristic function of the uniform distribution on $[-\alpha,\alpha]$, we have $g(y)=\int e^{i\sigma y}d\nu(\sigma)$, where $\nu$ is a symmetric probability measure with bounded density and support in $[-M,M]$, $M=16(\ell+1)$. All these quantities depend on $n$, but the constants $c,C$ below do not. From $\frac{\sinh\alpha\theta}{\alpha\theta}\le e^{\alpha^2\theta^2/6}$ it follows that $\int e^{\theta\sigma}d\nu(\sigma)\le e^{22\theta^2}$. Moreover,
\begin{equation}\label{g}
g(y)\le e^{-2|y|}\ \ (1\le|y|\le2^{\ell+1}),\qquad g(y)\le n^{-100}\Bigl(\frac{2^{\ell+1}}y\Bigr)^2\ \ (|y|\ge2^{\ell+1}).
\end{equation}
Indeed, for $2^i\le|y|<2^{i+1}$ the factor with index $i$ is at most $4^{-2^{i+2}}\le e^{-2|y|}$, and for $|y|\ge2^{\ell+1}$ the last factor is at most $\bigl(\frac{2^{\ell+1}}{8|y|}\bigr)^{2^{\ell+2}}$, where $2^\ell\ge20H$.

We put
\[
q(t)=\int(Ht)^{iH\sigma}\varphi(-iH\sigma)^{-1}d\nu(\sigma)\qquad(t>0).
\]
For large $n$ we have $M\le\ln^2H$, and by Lemma~\ref{L3}(a)
\[
|q|\le C\int(1+|\sigma|)^2e^{\pi|\sigma|/2}d\nu\le C.
\]
The function $q$ is real and $q(t)\to0$ as $t\to0$ by the Riemann--Lebesgue lemma. Since $\E(H/Z)^{iH\sigma}=\varphi(-iH\sigma)$, we have
\[
\E\,q(h/Z)=\int h^{iH\sigma}d\nu(\sigma)=g(H\ln h)\ge0 .
\]
Hence $q$ satisfies the conditions of Lemma~\ref{L1}. From $\E E^{-iH\sigma}=\Gamma(1-iH\sigma)$ we obtain
\[
u(x)=\E\,q(x/E)=\int(Hx)^{iH\sigma}\,\frac{\Gamma(1-iH\sigma)}{\varphi(-iH\sigma)}\,d\nu(\sigma).
\]
Let $k$ be the kernel~\eqref{k} with $P\equiv1$ and $L=(960+M)H$. For large $n$ we have $L\le\frac13H\ln^2H$. Condition~\eqref{P2c} is satisfied by Lemma~\ref{L3}(a), by~\eqref{G} and by the estimate after it. By Fourier inversion
\[
\int_0^\infty k(z)z^{-i\lambda}dz=\Gamma(1-i\lambda)/\varphi(-i\lambda)
\]
for $|\lambda|\le MH$, and consequently
\begin{equation}\label{u}
u(x)=\int_0^\infty k(z)\,g\Bigl(H\ln\frac{Hx}z\Bigr)dz=\frac1H\int_{\R}z\,k(z)\,g(y)\,dy,\qquad z=Hxe^{-y/H}.
\end{equation}

Let $\delta>0$. By Lemma~\ref{L2}(d) we choose $\vt_0\in(\ts,\ts+\delta)$ with $N(\vt_0)<0$ and take $x=e^{\vt_0/\sqrt H}$. Let $y_0=\ln H$.

For $|y|\le y_0$ we have $z=He^{\vt/\sqrt H}$ with
\[
\vt=\vt_0-y/\sqrt H=\vt_0+o(1)
\]
and by Lemma~\ref{L4}(d)
\[
z\,k_1(z)=\frac{\sqrt H}n\,e^{-\vt_0\sqrt H}\,e^y\bigl(N(\vt_0)+o(1)\bigr).
\]
The contribution of these $y$ to~\eqref{u} is
\[
\frac1{n\sqrt H}\,e^{-\vt_0\sqrt H}\bigl(N(\vt_0)+o(1)\bigr)\int_{-y_0}^{y_0}e^yg(y)\,dy .
\]
The last integral is at most $C$ by~\eqref{g} and at least $c$, because $g(y)\ge e^{-3/2}$ for $|y|\le\frac14$. This inequality follows from $\frac{\sin t}t\ge1-\frac{t^2}6$ and from $\ln(1-t)\ge-t-t^2$ for $0\le t\le\frac12$, which give
\[
\ln g(y)\ge-\frac{64}3y^2-\frac{2048}{63}y^4
\]
for $|y|\le\frac14$.

For $y_0\le|y|\le2^{\ell+1}$, from $e^s\ge1+s$ it follows that $z\ge H+\vt_0\sqrt H-y$. By Lemma~\ref{L4}(a)--(c)
\[
|z\,k_1(z)|\le CH\,e^{-H-\vt_0\sqrt H+y}.
\]
For $1\le z\le H$ this follows from $zk_1(z)\le CHe^{-z}$, for $z<1$ the right-hand side is at least $cH$, and for $z\ge H$ we use
\[
\Gamma(1+H)z^{-H}\le C\sqrt H\,e^{-H}(z/H)^{-H}.
\]
Together with $g(y)\le e^{-2|y|}$ and $e^{-H}\le\frac1n$ this shows that the contribution is at most
\[
\frac Cne^{-\vt_0\sqrt H}e^{-y_0}=\frac C{nH}e^{-\vt_0\sqrt H}.
\]

For $|y|\ge2^{\ell+1}$ the function $z\,k_1(z)$ is bounded and the contribution is $O(n^{-99})$. The contribution of $r$ is $O(n^{-49})$. Consequently, for large $n$
\[
u(x)\le-\frac c{n\sqrt H}\,|N(\vt_0)|\,e^{-\vt_0\sqrt H},
\]
and Lemma~\ref{L1} gives
\[
W_n^*-\frac12\ge\frac{c'}{n\sqrt H}e^{-(\ts+\delta)\sqrt H}
\]
with $c'=c'(\delta)>0$. Since $\sqrt H=\sqrt{\ln n}+o(1)$ and $\delta$ is arbitrary, the lower bound in Theorem~\ref{T1} is proved. Since $W_n\ge W_n^*$, the left-hand inequality in~\eqref{two} is proved as well.\qed

\section{Inversion of the averaging}

\begin{lemma}\label{L5}
For sufficiently large $n$ there are real, continuous and integrable functions $s$ on $(0,\infty)$ and $\rho$ on $\R$ with the following properties.

\textup{(a)} For every bounded measurable function $G$ on $(0,\infty)$
\[
\sum_{j=1}^nb_j\int_0^\infty s(v)\,G\Bigl(\frac jv\Bigr)dv=-\int_{\R}G(e^\xi)\rho(\xi)\,d\xi,\qquad\Bigl|\int_0^\infty s(v)\,dv-1\Bigr|\le n^{-20}.
\]

\textup{(b)} For every $\delta\in(0,\ts)$ and $n\ge n_\delta$ we have
\[
\int_0^\infty|s(v)|\,dv\le1+\frac1n\,e^{-(\ts-\delta)\sqrt H}.
\]

\textup{(c)} $s=s_1+s_2$, where $|s_1|\le CH$, $|s_2(v)|\le n^{-20}/v$ and $\int_0^\infty|s_2(v)|\,dv\le n^{-20}$.

\textup{(d)} $|\rho(\xi)|\le n^{-5}/(1+\xi^2)$ for $|\xi|\ge\frac18$ and $\int_{\R}|\rho|\le C\ln H$. If $A$ is holomorphic in a neighbourhood of the rectangle $|\Re\xi|\le\frac18$, $|\Im\xi|\le\frac1{16}$ and $|A|\le S$ on this rectangle, then
\[
\Bigl|\int_{-1/8}^{1/8}A\rho\,d\xi-A(0)\Bigr|\le Sn^{-5}.
\]

\end{lemma}

\begin{proof}
Let $\Lambda=480H$ and
\[
\rho_0(\xi)=\frac{\sin\Lambda\xi}{\pi\xi}\,e^{-512H\xi^2},\qquad
p(w)=\int_{\R}\rho_0(\xi)e^{w\xi}d\xi=\frac1{32\sqrt{2\pi H}}\int_{-\Lambda}^\Lambda\exp\frac{(w-i\sigma)^2}{2048H}\,d\sigma .
\]
The function $p$ is entire. Let $w=x+i\lambda$ and $-2\le x\le H+1$. The modulus of the integrand is $\exp\frac{x^2-(\lambda-\sigma)^2}{2048H}$. Hence $|p(w)|\le n$. The integral over the whole line with the same factor in front is exactly $1$ for every $w$, which gives $|p(w)-1|\le n^{-20}$ for $|\lambda|\le240H$. For $|\lambda|\ge2\Lambda-1$ we have $|p(w)|\le e^{-110H-c\lambda^2/H}$. Let $P=p$ and $L=2\Lambda=960H$, and for this $L$ fix a function $\chi$ as before~\eqref{P1c}. Condition~\eqref{P1c} is satisfied. Condition~\eqref{P2c} is satisfied as well, because for $|\Im w|\le2L+1$ we have $\frac{|\Im w|}H\le1921$ and by Lemma~\ref{L3}(a) $|\varphi(w)|^{-1}\le C$, and for $|\Im w|\ge1$ we have
\[
|\Gamma(1+w)|\le C\,\Gamma(1+\max(\Re w,0)).
\]
Let $k$ be the corresponding kernel~\eqref{k}, let $s(v)=H\,k(Hv)$ and let $\rho$ be the function with
\[
\int_{\R}\rho(\xi)e^{i\lambda\xi}d\xi=\chi(\lambda)p(i\lambda).
\]
The functions $s$ and $\rho$ are continuous. They are real, because $\chi$ is even and $p(\bar w)=\overline{p(w)}$. By Lemma~\ref{L4}, $s$ is integrable, and $\rho$ is integrable by the first part of (d), which does not depend on (a)--(c).

(a) By~\eqref{k} and
\[
\Gamma(1+w)/\varphi(w)=H^w/B(w)
\]
we have
\[
\int_0^\infty s(v)v^{i\lambda}dv=\chi(\lambda)p(i\lambda)/B(i\lambda).
\]
For $\lambda=0$ this is $p(0)$, because $B(0)=1$. For $G(t)=t^{i\lambda}$ the left-hand side of the equality in (a) is
\[
\sum_{j\ge1}b_jj^{i\lambda}\int s(v)v^{-i\lambda}dv=-B(-i\lambda)\cdot\chi(\lambda)p(-i\lambda)/B(-i\lambda)=-\chi(\lambda)p(i\lambda),
\]
because $\rho_0$ is even and hence $p(-i\lambda)=p(i\lambda)$. The right-hand side has the same value. Both sides are integrals of $G(e^\xi)$ with respect to finite signed measures, and two such measures with equal Fourier transforms coincide.

(b) Let $z_\delta=H\exp\frac{\ts-\delta/2}{\sqrt H}$. By Lemma~\ref{L4}(a), (b), (d) and Lemma~\ref{L2}(d), $k_1>0$ on $(0,z_\delta]$. By Lemma~\ref{L4}(c)
\[
\int_{z_\delta}^\infty|k_1|\,dz\le C\,\frac{\Gamma(1+H)}H\,z_\delta^{-H}\le\frac C{n\sqrt H}\,e^{-(\ts-\delta/2)\sqrt H}.
\]
Consequently
\[
\int_0^\infty|s|\,dv=\int_0^\infty|k|\,dz\le\int_0^\infty k\,dz+2\int_{z_\delta}^\infty|k_1|\,dz+2\int_0^\infty|r|\,dz,
\]
and $\int_0^\infty k\,dz=p(0)$.

(c) We take $s_1(v)=H\,k_1(Hv)$ and $s_2(v)=H\,r(Hv)$. The function $k_1$ is bounded, and for $r$ we apply the estimate from Lemma~\ref{L4}.

(d) The Fourier transform of $\rho-\rho_0$ is $(\chi(\lambda)-1)p(i\lambda)$. It is supported in $|\lambda|\ge960H$ and, together with its first two derivatives, is at most $n^{-100}e^{-c\lambda^2/H}$ in modulus. Hence $|\rho-\rho_0|\le n^{-20}/(1+\xi^2)$. For $|\xi|\ge\frac18$ we have $e^{-512H\xi^2}\le e^{-7H}e^{-64\xi^2}$. The estimate for $\int|\rho|$ follows from
\[
\int_{\R}\bigl|\tfrac{\sin\Lambda\xi}\xi\bigr|e^{-512H\xi^2}d\xi\le C\ln\bigl(2+\tfrac\Lambda{\sqrt H}\bigr).
\]
For the last statement we write
\[
\frac{\sin\Lambda\xi}{\pi\xi}=\frac1{2\pi i\xi}(e^{i\Lambda\xi}-e^{-i\Lambda\xi}),
\]
let the contour pass below the origin and move it for the two terms to $\Im\xi=\frac1{16}$ and $\Im\xi=-\frac1{16}$, respectively. The pole at zero gives $A(0)$. On the horizontal segments the integrand is $O(Se^{-30H+2H})$, and on the vertical segments $\Re\xi=\pm\frac18$, $|\Im\xi|\le\frac1{16}$ it is $O(Se^{-6H})$.
\end{proof}

\section{Local polynomials}

\begin{lemma}\label{L6}
Let $n\ge8$, $\bar R>0$, let $f$ be continuous on $[0,n\bar R]$ and let $|D_hf(x)|\le1$ for $0\le x<x+nh\le n\bar R$. For $0<s\le\bar R$ let $I_s$ be the polynomial of degree at most $n$ that interpolates $\int_0^vf$ at the points $v=0,s,\dots,ns$. Then for $0<d\le\bar R$ the following statements hold.

\textup{(a)}
\[
|f(dt)-I_d'(dt)|\le CH\big/\min\bigl\{\tbinom ni,\tbinom n{i+1}\bigr\}
\]
for $i\le t\le i+1$, $0\le i\le n-1$.

\textup{(b)}
\[
|f(0)-I_d'(0)|\le1\quad\text{and}\quad |I_d'(dt)-I_d'(0)|\le CH^2+|I_{\bar R}'(dt)-I_{\bar R}'(0)|
\]
for complex $t$ with $|t|\le5$, $|\arg t|\le1$.
\end{lemma}

\begin{proof}
(a) The function $g(t)=f(dt)-I_d'(dt)$ on $[0,n]$ satisfies $|D_hg|\le1$, and $G(t)=\int_0^tg$ vanishes at $0,1,\dots,n$. Let
\[
Q(t)=t\prod_{j=1}^n(1-\tfrac tj).
\]
Then $Q'(j)=1/b_j$. For non-integer $t\in(0,n)$
\[
\int_0^1D_rg((1-r)t)\,dr=\sum_{j=0}^nb_j\frac{G(j)-G(t)}{j-t}=G(t)\sum_{j=0}^n\frac{b_j}{t-j}=\frac{G(t)}{Q(t)},
\]
so $|G|\le|Q|$ on $[0,n]$.

Let the points $z_j=z_0+j\theta$, $0\le j\le n$, lie in $[0,n]$, let $I$ be the polynomial of degree at most $n$ with $I(z_j)=G(z_j)$ and let
\[
a_j=\int_0^1D_{r\theta}g(z_j-jr\theta)\,dr.
\]
Subtracting $I'$ does not change the differences, and $G-I$ vanishes at the nodes. Hence
\begin{equation}\label{aj}
a_j=b_j\bigl(g(z_j)-I'(z_j)\bigr),\qquad|a_j|\le1,\qquad\sum_{j=0}^na_j=D_\theta g(z_0).
\end{equation}
From
\[
I(z_0+\theta v)=\sum_kp_k\frac{Q(v)}{v-k}
\]
with $p_k=b_kG(z_k)$ we find
\[
\theta\,b_iI'(z_i)=\sum_{k\ne i}\frac{p_k}{i-k}+(H_i-H_{n-i})p_i,\qquad H_m=\sum_{l=1}^m\frac1l,
\]
and consequently
\[
|g(z_i)|\le\binom ni^{-1}\bigl(1+\tfrac{3H}\theta\max_k|p_k|\bigr).
\]

Let $t=i+\beta$ and $0\le\beta\le\frac{n-i}{n+1}$. We take $\alpha=\frac\beta{n-i}\le\frac1{n+1}$, $\theta=1-\alpha$ and $z_j=j+(n-j)\alpha$. Then $z_i=t$. With $\beta_j=(n-j)\alpha\in[0,1)$ we have
\[
|p_j|\le\binom nj|Q(j+\beta_j)|=\beta_j\prod_{m=1}^j\Bigl(1+\frac{\beta_j}m\Bigr)\prod_{m=1}^{n-j}\Bigl(1-\frac{\beta_j}m\Bigr)\le e^{\beta_j(H_j-H_{n-j})}\le C,
\]
because $H_j-H_{n-j}\le1+\ln\frac n{n-j}$ and $\beta_j\le\frac{n-j}n$. We obtain (a) with denominator $\binom ni$. If $\beta>\frac{n-i}{n+1}$, we apply the same argument to $g(n-t)$. Then the integer part of $n-t$ is $n-i-1$ and the fractional part is at most $\frac{i+1}{n+1}$, which gives the denominator $\binom n{i+1}$.

(b) Let $a_j(s)$ be the averages~\eqref{aj} for the function $f$ and the grid $0,s,\dots,ns$, that is,
\[
a_j(s)=b_j(f(js)-I_s'(js)).
\]
For $j=0$ we obtain $|f(0)-I_d'(0)|\le1$. Differentiating $I_s(js)=\int_0^{js}f$ with respect to $s$, we find
\[
(\partial_sI_s)(js)=j(f(js)-I_s'(js))=ja_j(s)/b_j.
\]
Lagrange interpolation at these points gives, with $v=st$,
\[
(\partial_sI_s)(st)=\sum_{j=1}^nja_j(s)\frac{Q(t)}{t-j}=-\sum_{j=1}^na_j(s)\,t\,\Pi_j(t),\qquad\Pi_j(t)=\prod_{k\ne j}\Bigl(1-\frac tk\Bigr).
\]
Let $\Pi(t)=\prod_{k=1}^n(1-\frac tk)$. From $\Pi_j=\Pi+\frac tj\Pi_j$ it follows that
\[
\sum_{j=1}^na_j\,t\,\Pi_j(t)=t\,\Pi(t)\sum_{j=1}^na_j+t^2\sum_{j=1}^n\frac{a_j}j\Pi_j(t)=:q_s(t).
\]
In the sector $|t|\le5$, $|\arg t|\le1$ we have $|1-\frac tk|\le1$ for $k\ge5$, because $5<10\cos1$. Hence $\Pi$ and $\Pi_j$ are $O(1)$, and their derivatives are $O(H)$. Moreover, $\bigl|\sum_{j\ge1}a_j\bigr|\le2$ by~\eqref{aj}, and $\sum_j\frac{|a_j|}j\le H$. Consequently $|q_s'(t)-q_s'(0)|\le CH^2|t|$. Differentiating with respect to $v$ and integrating with respect to $s$, we obtain
\[
\bigl(I_d'(v)-I_d'(0)\bigr)-\bigl(I_{\bar R}'(v)-I_{\bar R}'(0)\bigr)=\int_d^{\bar R}\Bigl(q_s'\bigl(\tfrac vs\bigr)-q_s'(0)\Bigr)\frac{ds}s .
\]
For $v=dt$ the modulus of the right-hand side is at most
\[
CH^2|t|\cdot d\int_d^\infty\frac{ds}{s^2}=CH^2|t|.\qedhere
\]
\end{proof}

\begin{lemma}\label{L7}
Under the conditions of Lemma~\ref{L6}, let $0\le x<y\le\bar R$, $\delta=y-x$, $d=\frac{2y}7$, let $|f|\le C_0H$ on $[0,n\bar R]$ with an absolute constant $C_0$ and let $|I_{\bar R}'(dt)-I_{\bar R}'(0)|\le1$ for all complex $t$ with $|t|\le5$, $|\arg t|\le1$. Then for the function $\rho$ of Lemma~\ref{L5}
\[
\int_{-1/8}^{1/8}f(x+\delta e^\xi)\rho(\xi)\,d\xi=f(y)+O(n^{-2}).
\]
\end{lemma}

\begin{proof}
Let $J(t)=I_d'(dt)$ and $t(\xi)=(x+\delta e^\xi)/d$. For real $\xi$ with $|\xi|\le\frac18$ we have
\[
t(\xi)\in[\tfrac72e^{-1/8},\tfrac72e^{1/8}]\subset[3,4]
\]
and by Lemma~\ref{L6}(a)
\[
f(x+\delta e^\xi)=J(t(\xi))+O(Hn^{-3}).
\]
For $|\Re\xi|\le\frac18$, $|\Im\xi|\le\frac1{16}$ the numerator of $t(\xi)$ is the sum of a nonnegative number and a complex number whose argument is at most $\frac1{16}$ in modulus, so $|t(\xi)|\le4$ and $|\arg t(\xi)|\le1$. By Lemma~\ref{L6}(b), $|J(t(\xi))|\le CH^2$. By Lemma~\ref{L5}(d) the integral is
\[
J(t(0))+O(H^2n^{-5}+Hn^{-3}\ln H)=f(y)+O(n^{-2}).\qedhere
\]
\end{proof}

\section{The upper bounds}

\begin{lemma}\label{L8}
Let $g\in C[0,n]$, $B_0\ge0$,
\[
x(\alpha)=n\sin^2\frac\alpha2\quad\text{and}\quad |g(x(\alpha))-g(x(\beta))|\le A_0+B_0(\alpha-\beta)^2
\]
for all $\alpha,\beta\in[0,\pi]$. Then
\[
E_{n-1}(g)\le\frac12A_0+CB_0n^{-2}.
\]

\end{lemma}

\begin{proof}
Let $G$ be the even $2\pi$-periodic extension of $g(x(\alpha))$. For $G$ the inequality remains true for all real $\alpha,\beta$, because $G(\alpha)$ depends only on the distance from $\alpha$ to $2\pi\mathbb Z$, and the distances for $\alpha$ and $\beta$ differ by at most $|\alpha-\beta|$. Let
\[
m(\alpha)=\inf_\beta\bigl(G(\beta)+2B_0(\alpha-\beta)^2\bigr).
\]
The choice $\beta=\alpha$ gives
\[
m(\alpha-\tau)\le G(\alpha)+2B_0\tau^2.
\]
On the other hand,
\[
G(\beta)+2B_0(\alpha-\tau-\beta)^2\ge G(\alpha)-A_0-B_0\theta^2+2B_0(\theta-\tau)^2\ge G(\alpha)-A_0-2B_0\tau^2,\qquad\theta=\alpha-\beta .
\]
Let $K$ be a nonnegative even trigonometric Jackson kernel of degree at most $n-1$ with
\[
\int_{-\pi}^\pi K=1\quad\text{and}\quad \int_{-\pi}^\pi\tau^2K(\tau)d\tau\le Cn^{-2}
\]
(see~\cite{DL}). Then
\[
\frac12A_0+\int_{-\pi}^\pi m(\alpha-\tau)K(\tau)d\tau
\]
is an even trigonometric polynomial of degree at most $n-1$, that is, an algebraic polynomial of degree at most $n-1$ in $x(\alpha)$, and it differs from $G(\alpha)$ by at most $\frac12A_0+CB_0n^{-2}$.
\end{proof}

\subsection*{Proof of the right-hand inequality in Theorem \ref{T2}}

We may assume that $n$ is large, the interval is $[0,n]$ and $\omega_n(f)\le1$. Let $g=f-I_1'$, where $I_1$ is the polynomial of Lemma~\ref{L6} for $\bar R=1$. Then $E_{n-1}(g)=E_{n-1}(f)$, $|D_hg|\le1$, and the polynomial $I_1$ corresponding to $g$ is zero. By Lemma~\ref{L6}(a) with $d=1$
\begin{equation}\label{gb}
|g(t)|\le CH\big/\min\bigl\{\tbinom ni,\tbinom n{i+1}\bigr\}\qquad(i\le t\le i+1,\ 0\le i\le n-1).
\end{equation}
In particular $|g|\le CH$, and the conditions of Lemma~\ref{L7} are satisfied for $f=g$, $\bar R=1$.

\smallskip\emph{Step 1.} We shall prove that for $0\le x<y\le1$
\begin{equation}\label{cmp}
|g(x)-g(y)|\le1+C\Bigl(\frac1n+(y-x)H^3\Bigr).
\end{equation}
Let $\delta=y-x$, $b=1-\frac xn$ and $\bar g=g$ on $[0,n]$, $\bar g=0$ beyond $n$. Lemma~\ref{L5}(a) for $G(t)=\bar g(x+\delta t)$ gives
\begin{equation}\label{id}
\int_0^\infty s(v)\sum_{j=0}^nb_j\,\bar g\Bigl(x+\frac{j\delta}v\Bigr)dv=g(x)-\int_{\R}\bar g(x+\delta e^\xi)\rho(\xi)\,d\xi+O(n^{-10}).
\end{equation}
By Lemma~\ref{L5}(d) and Lemma~\ref{L7} the right-hand side is $g(x)-g(y)+O(n^{-2})$. The part of the left-hand side with $v\ge\delta/b$ is at most $\int|s|\le1+\frac1n$ in modulus by Lemma~\ref{L5}(b), because then the step $\frac\delta v$ is at most $b$, the nodes lie in $[0,n]$ and the sum is $D_{\delta/v}g(x)$. There remains the part
\[
\mathcal T=\int_0^{\delta/b}s(v)\sum_{j=0}^nb_j\,\bar g\Bigl(x+\frac{j\delta}v\Bigr)dv .
\]
The term with $j=0$ is $O(\delta H^2+n^{-10})$ by Lemma~\ref{L5}(c). In the remaining terms we substitute $t=x+j\delta/v$, write $\tau=t-x$ and obtain
\[
\int_{x+b}^ng(t)\,\mathcal M(t)\,dt,\qquad\mathcal M(t)=\frac\delta{\tau^2}\sum_{1\le j<\tau/b}j\,b_j\,s\Bigl(\frac{\delta j}\tau\Bigr).
\]
Here $x+b\ge1$ and $t-1\le\frac\tau b\le t$. Let $i\le t<i+1$, $1\le i\le n-1$. Then $\tau\ge\frac i4$ and only terms with $j\le i$ occur in the sum.

First let $i\le\frac n2$. We have $\sum_{j\le i}\binom nj\le\sigma_i\binom ni$ with $\sigma_i=\frac{n+1}{n-2i+1}$. By~\eqref{gb} we also have $|g(t)|\le CH/\binom ni$, because $\binom n{i+1}\ge\frac12\binom ni$ for $i\le\frac n2$. By Lemma~\ref{L5}(c)
\[
|g(t)\mathcal M(t)|\le\frac{CH}{\binom ni}\Bigl(\frac{\delta H}{i^2}\,i\,\sigma_i\binom ni+\frac{n^{-20}}i\,\sigma_i\binom ni\Bigr)\le C\,(\delta H^2+n^{-19})\,\frac{\sigma_i}i .
\]
Since $\sum_{i\le n/2}\frac{\sigma_i}i\le CH$, these $t$ contribute $O(\delta H^3+n^{-10})$.

Let $i>\frac n2$. The functions $s$ and $\rho$ are continuous, and comparing the densities in Lemma~\ref{L5}(a) gives
\[
\frac\delta{\tau^2}\sum_{j=1}^njb_js(\tfrac{\delta j}\tau)=-\frac1\tau\rho(\ln\tfrac\tau\delta),
\]
which is $O(n^{-5})$ by Lemma~\ref{L5}(d), because $\tau>\frac n2-1$ and $\delta\le1$. Hence, up to $O(n^{-5})$, $\mathcal M(t)$ is minus the same sum taken over $j\ge\frac\tau b$, and for almost every $t$ only terms with $j\ge i$ occur in it. We have $|g(t)|\le CH/\binom n{i+1}$ and
\[
\sum_{j\ge i}\binom nj\le\binom n{i+1}\Bigl(\frac{i+1}{n-i}+\frac{n+1}{2i+3-n}\Bigr).
\]
Hence
\[
|g(t)\mathcal M(t)|\le CH\bigl(\tfrac{\delta H}{n^2}\,n+n^{-20}\bigr)\bigl(\tfrac n{n-i}+\tfrac n{2i+3-n}\bigr)+O(Hn^{-5})
\]
and the sum over $\frac n2<i\le n-1$ is $O(\delta H^3+n^{-3})$. Thus $|\mathcal T|\le C(\delta H^3+n^{-2})$ and~\eqref{cmp} is proved.

\smallskip\emph{Step 2.} We shall prove that for all $\alpha,\beta\in[0,\pi]$
\begin{equation}\label{ang}
|g(x(\alpha))-g(x(\beta))|\le1+\frac Cn+CnH^5(\alpha-\beta)^2 .
\end{equation}
Let $x=x(\alpha)<y=x(\beta)$. The function $g(n-t)$ also has differences bounded by $1$, and the corresponding polynomial $I_1$ is also zero, because $\int_0^jg(n-u)\,du=0$ for $j=0,1,\dots,n$. Hence~\eqref{gb}, \eqref{cmp} and Lemma~\ref{L6} hold for it as well, and we may assume that $x+y\le n$. Let $\eta_1>0$ be a small absolute constant.

If $y\le\frac72$ and $x\ge(1-\eta_1H^{-2})y$, we put $d=\frac{2y}7\le1$ and $J(t)=I_d'(dt)$. By Lemma~\ref{L6}, $|J|\le CH^2$ in the sector $|t|\le5$, $|\arg t|\le1$, so $|J'|\le CH^2$ on $[3,4]$ and
\[
|g(x)-g(y)|\le C\eta_1+O(Hn^{-3})\le1.
\]

If $y\le1$ and $x<(1-\eta_1H^{-2})y$, then $\frac\alpha\beta\le\sqrt{x/y}\le1-\frac{\eta_1}{2H^2}$, because $\frac{\sin t}t$ is decreasing. Consequently $\alpha+\beta\le\frac{4H^2}{\eta_1}(\beta-\alpha)$ and
\[
y-x=n\sin\frac{\beta-\alpha}2\sin\frac{\beta+\alpha}2\le\frac n4(\beta-\alpha)(\beta+\alpha)\le\frac{nH^2}{\eta_1}(\beta-\alpha)^2,
\]
and~\eqref{ang} follows from~\eqref{cmp}.

If $x<1<y$ and $x<(1-\eta_1H^{-2})y$, then
\[
\frac{\sqrt n}2(\beta-\alpha)\ge\sqrt y-\sqrt x\ge\frac{\eta_1}{2H^2}.
\]
Hence $nH^5(\beta-\alpha)^2\ge\eta_1^2H$ and~\eqref{ang} follows from $|g|\le CH$.

If $x\ge1$, then $y\le n-1$ and by~\eqref{gb}
\[
|g(x)|+|g(y)|\le CH/n\le1.
\]
These cases exhaust all possibilities, because for $x<1<y$ and $x\ge(1-\eta_1H^{-2})y$ we have $y\le\frac72$.

\smallskip\emph{Step 3.} From~\eqref{ang} and Lemma~\ref{L8} it follows that
\[
E_{n-1}(f)=E_{n-1}(g)\le\frac12+\frac Cn+\frac{CH^5}n.
\]
For the remaining finitely many $n\ge2$ it suffices to increase $C$, since every $W_n$ is finite.\qed

\subsection*{Proof of the upper bound in Theorem \ref{T1}}

Let $f$ be continuous on $[0,\infty)$ and let $\omega_n(f)\le1$. By Theorem~\ref{T2}
\[
E_{n-1}(f)\le W_n^*\le W_n\le C.
\]
After subtracting a polynomial we may assume that $|f|\le C$. Then
\[
E_{n-1}(f)=\frac12(\sup f-\inf f).
\]

Let $0\le x<y$, $\delta=y-x$ and $d=\frac{2y}7$. The polynomials $t\mapsto I_{\bar R}'(\bar Rt)$ are of degree at most $n-1$, and by Lemma~\ref{L6}(a), applied with $\bar R$ in place of $d$, they are bounded on $[0,n]$ uniformly in $\bar R$. For fixed $n$ their coefficients are then bounded as well, which gives $I_{\bar R}'(dt)-I_{\bar R}'(0)\to0$ as $\bar R\to\infty$ uniformly for complex $t$ with $|t|\le5$. Hence there is $\bar R$, depending on $n$, $y$ and $f$, for which the conditions of Lemma~\ref{L7} are satisfied. The estimate in Lemma~\ref{L7} does not depend on $\bar R$.

We apply Lemma~\ref{L5}(a) to $G(t)=f(x+\delta t)$. All nodes $x+\frac{j\delta}v$ lie in $[0,\infty)$, so the left-hand side in the analogue of~\eqref{id} is $\int_0^\infty s(v)D_{\delta/v}f(x)\,dv$ and its modulus is at most $\int|s|$. The right-hand side is $f(x)-f(y)+O(n^{-2})$ by Lemma~\ref{L5}(d) and Lemma~\ref{L7}. By Lemma~\ref{L5}(b)
\[
|f(x)-f(y)|\le1+\frac1n\,e^{-(\ts-\delta')\sqrt H}+Cn^{-2}
\]
for every $\delta'\in(0,\ts)$ and $n\ge n_{\delta'}$. The constants do not depend on $x$ and $y$. Consequently $W_n^*-\frac12\le\frac1ne^{-(\ts-\delta')\sqrt H}$ for large $n$, which completes the proof.\qed

\section{Numerical values}\label{s10}

The theorems are asymptotic and their proofs use no numerical computations. The numbers in this section were computed in double precision and serve only as an illustration.

We find the number $\ts$ from~\eqref{Ndef} with
\[
1/\Phi(i\tau)=2e^{-\tau^2/2}/\mathsf w(\tau/\sqrt2),
\]
where $\mathsf w$ is the Faddeeva function. We obtain $\ts=1.298761639\ldots$ and $N(0)=0.69437\ldots$. Table~\ref{t1} shows the first zero $z_*>H$ of the function $k_1$ for $P\equiv1$. Here the integral for $k_1$ is taken over the segment $\Re w=H$, $|\Im w|\le\Lambda_0$, where $\Lambda_0$ is chosen so that the integrand has decreased by a factor of $10^{10}$. If we stop as soon as the integrand has decreased by a factor of $10^6$, the digits in the table are the same. By Lemma~\ref{L4}(d) the limit of $\sqrt H\ln(z_*/H)$ is $\ts$. The difference $\ts-\sqrt H\ln(z_*/H)$ multiplied by $\sqrt H$ lies between $0.59$ and $0.78$ for all $n$ in the table.

\begin{table}[ht]\centering\small
\begin{tabular}{@{}lccccccc@{}}
\toprule
$n$ & $10^2$ & $10^4$ & $10^8$ & $10^{16}$ & $10^{32}$ & $10^{64}$ & $10^{250}$\\
\midrule
$z_*/H$ & $1.522$ & $1.400$ & $1.296$ & $1.214$ & $1.152$ & $1.108$ & $1.055$\\
$\sqrt H\ln(z_*/H)$ & $0.957$ & $1.053$ & $1.130$ & $1.185$ & $1.222$ & $1.247$ & $1.274$\\
\bottomrule
\end{tabular}
\caption{The first zero $z_*>H$ of the kernel $k_1$. The limit of the last row is $\ts=1.2987\ldots$.}\label{t1}
\end{table}

Lemma~\ref{L1} gives lower bounds for specific $n$ as well. The best function $q$ is a solution of a linear programming problem. We seek $\min\E\,q(1/E)$ subject to the constraints $|q|\le1$ and $\E\,q(h/Z)\ge0$ for every $h$. By duality the minimum is minus the distance in $L_1$ from the density of $E$ to the cone of scale mixtures of the density of $Z$. We solved the problem for functions $q$ that are piecewise constant in $\ln t$ with step $0.02$ and equal to zero for small $t$. We imposed the constraint on a grid in $\ln h$ with step $5\cdot10^{-5}$ and checked it on a grid that is $10$ times finer. The remaining violation is below $2\cdot10^{-10}$ and does not change the digits in the table.

\begin{table}[ht]\centering\small
\begin{tabular}{@{}lccccccc@{}}
\toprule
$n$ & $10$ & $15$ & $20$ & $30$ & $50$ & $100$ & $500$\\
\midrule
Lemma~\ref{L1} & $2.6\cdot10^{-5}$ & $2.1\cdot10^{-5}$ & $1.7\cdot10^{-5}$ & $1.1\cdot10^{-5}$ & $6.6\cdot10^{-6}$ & $2.9\cdot10^{-6}$ & $3.8\cdot10^{-7}$\\
$2^{-n-1}$ & $4.9\cdot10^{-4}$ & $1.5\cdot10^{-5}$ & $4.8\cdot10^{-7}$ & $4.7\cdot10^{-10}$ & $4.4\cdot10^{-16}$ & $3.9\cdot10^{-31}$ & $1.5\cdot10^{-151}$\\
\midrule
normalized & $0.0024$ & $0.0033$ & $0.0039$ & $0.0046$ & $0.0052$ & $0.0056$ & $0.0056$\\
\bottomrule
\end{tabular}
\caption{Lower bounds for $W_n^*-\frac12$ from Lemma~\ref{L1} and from~\cite{So}. The last row is the unrounded bound from Lemma~\ref{L1} multiplied by $n\,e^{\ts\sqrt H}$.}\label{t2}
\end{table}

For the values $n\ge15$ shown, the bound from Lemma~\ref{L1} is better (Table~\ref{t2}). From Theorem~\ref{T1} and Section~\ref{s6} it follows that for the exact solution of the linear programming problem the numbers in the last row are $e^{o(\sqrt{\ln n})}$. For $n$ from $20$ to $500$ they vary from $0.0039$ to $0.0056$, while the bound itself decreases by a factor of more than $40$.

\section{Conclusions}

We have shown that $W_n-\frac12=n^{-1+o(1)}$, so the exponent $1$ is exact. For the half-line the result is sharper, since the second term in the logarithm of $W_n^*-\frac12$ is found together with its constant $\ts$. Both results have a common source, namely how far the exponential distribution is from a scale mixture of the law of the maximum of $n$ independent exponential random variables. An exact representation exists only for $n=1,2$ (Proposition~\ref{P1}), which explains why these cases are special. For $n\ge3$ the strict inequality $W_n^*>\frac12$ is proved in a note linked in~\cite{KB} and, with a better bound, in~\cite{So}.

The theorems are asymptotic and do not give practically useful constants. Lemma~\ref{L4} requires $\frac13\ln^2H\ge960$, that is, $\ln n$ at least of order $10^{23}$. For smaller $n$ the right-hand inequality in Theorem~\ref{T2} follows only from the fact that every $W_n$ is finite, so the constant $C$ that the proof gives is enormous. The numbers in Section~\ref{s10} show that the behaviour described here is visible for much smaller $n$.

Two questions remain open. The first concerns the power of the logarithm in Theorem~\ref{T2}, which we have not optimized. In our proof it comes from the steps for which some of the nodes fall outside the interval and from the passage to the angular variable. Neither of these occurs on the half-line. The second is whether $W_n-\frac12$ has the same asymptotics as $W_n^*-\frac12$.

\medskip\textbf{Acknowledgements and tools used.} In developing and checking the proofs, in the computations and in preparing the text the author used the system Claude (Anthropic) as an auxiliary tool. The responsibility for the content lies entirely with the author.

\end{document}